\documentclass[10pt,a4paper,reqno]{amsart}
\usepackage{amsmath,amsthm,amsfonts,amssymb,mathrsfs,hyperref}
\numberwithin{equation}{section}

\newtheorem{theorem}{Theorem}[section]
\newtheorem{lemma}[theorem]{Lemma}
\newtheorem{proposition}[theorem]{Proposition}
\newtheorem{corollary}[theorem]{Corollary}
\theoremstyle{definition}
\newtheorem{definition}[theorem]{Definition}
\theoremstyle{remark}
\newtheorem{remark}[theorem]{Remark}

\newcommand{\Lp}{L^p(\Omega,\mu)}
\newcommand{\Bzero}{B_0(\Omega)}

\newcommand{\bb}{\mathbb}

\newcommand{\norm}[1]{\left\|#1\right\|}

\begin{document}

\title[Non-locally convex Lebesgue spaces under a   strict topology]{Non-locally convex Lebesgue spaces under a   strict topology}
\author[Saeid Maghsoudi]{Saeid Maghsoudi}
\address{Department of Mathematics, University of Zanjan, Zanjan 45195-313, Iran}
\email{s\_maghsodi@znu.ac.ir}

\begin{abstract}
Let $(\Omega,\Sigma,\mu)$  be a measure space and let $0<p<1$. We study the strict topology on $L^p(\Omega,\mu)$ induced by the Banach algebra of bounded measurable functions vanishing at infinity. Among other things, we give an explicit neighbourhood description and establish some topological properties, such as metrizability, barrelledness, and bornologicality, and prove completeness for localizable measure spaces. We characterize the continuous dual for any measure spaces. Finally, as an application, we show that, for discrete groups, convolution is separately continuous for the strict topology, whereas joint continuity holds exactly when the group is finite.
\end{abstract}

\maketitle

\section{Introduction}

The strict topology has a long and influential history in
functional analysis. It originated in the work of Buck
\cite{Buck1958}, who introduced this topology in 1958 on
the space of bounded continuous functions on a locally
compact Hausdorff space. The theory subsequently developed
in several directions, becoming an important tool in the
study of function spaces, topological algebras, operator
algebras and duality. A significant generalization was
introduced by Busby \cite{Busby1968} in the setting of
$C^*$-algebras and their multiplier algebras. Subsequently,
Sentilles and Taylor \cite{SentillesTaylor1969} developed
the general strict topology for Banach modules over Banach
algebras possessing bounded approximate identities. These
developments were followed by extensions to locally convex
modules over locally convex algebras by Shantha
\cite{Shantha2004,Shantha2005}. In parallel, Khan
\cite{Khan1979} studied strict topologies on spaces of
vector-valued continuous functions without requiring the
range space to be locally convex. His later work
\cite{KhanStrict,KhanHom} established a general framework
for strict topologies on topological modules, in which
the underlying module and algebra are allowed to be
general Hausdorff topological vector spaces and
topological algebras, respectively.

A further important development was the appearance of
strict-type topologies on Lebesgue spaces.   A. I. Singh \cite{Singh1999}  constructed a locally convex topology
$\beta_1$ on $L^1(G)$ for which the strong dual can be
identified with $L^\infty_0(G)$, the space of essentially
bounded measurable functions vanishing at infinity. This
construction provided a Lebesgue-space counterpart of the
classical strict topology.  The ideas developed by Singh were subsequently investigated
and extended by the author and his collaborators. For example, strict-type topologies on discrete weighted Lebesgue
spaces and  vector-valued  
weighted function spaces has been investigated in \cite{MaghsoudiNasr2011,MaghsoudiMixed2011,MaghsoudiBochner2013,maghakse}. Also the strict topology has been investigated for more general setting of measure spaces on locally compact groups and semigroups in \cite{sam1,sam2}.
 For more recent works on strict topology see,
 for example, \cite{maghakse,nova}

 The present work contributes
to this line of research by investigating the strict
topology on non-locally convex Lebesgue spaces
$L^p(\Omega,\mu)$ for $0<p<1$. The systematic study of the spaces $L^p(\Omega,\mu)$ for
$0<p<1$ can be traced back to the pioneering work of
M.~M. Day \cite{Day1940}. 
The spaces are complete metrizable topological vector spaces, but
unlike the classical spaces $L^1$ and $L^p$ with
$p\geq1$, these spaces are not locally convex. Their
natural topology is generated by the translation-invariant
metric
\[
 d_p(f,g)=\int_\Omega |f-g|^p\,d\mu.
\]
Consequently, the usual seminorm-based methods of locally
convex analysis are not directly available.

Our aim in this paper is to  introduce and study the strict topology $\beta$ induced on $L^p(\Omega)$ as a $B_0(\Omega)$-module for $0<p<1$. In particular,  we identify the
dual space of $(L^p(\Omega), \beta)$ and examine when
this space is metrizable, barrelled, and bornological. We also prove completeness under a
localizability assumption on the measure space and
give a description of its continuous dual in the
$\sigma$-finite case, distinguishing the atomic and
nonatomic parts of the measure space.

Finally, we investigate the algebraic implications
of this topology in the setting of discrete groups.
For $0<p<1$, we prove that convolution is separately
continuous with respect to the strict topology and
that the resulting complete algebra is a
semitopological algebra. We also show that joint
continuity of multiplication holds precisely when
the underlying discrete group is finite.

\section{Definition and Fundamental Properties}

Our terminology concerning topological vector spaces and measure theory is standard and can be found, for example, in \cite{edw,Fremlin,zan}.    The set of natural numbers and the set of real numbers are denoted by $\mathbb{N}$ and $\mathbb{R}$, respectively.  Let $(\Omega, \Sigma, \mu)$ be a measure space and $L^0(\Omega)$ be the set  of all $\mu$-equivalence classes of (real-valued) measurable functions on $\Omega$. For $0< p < \infty$, the Lebesgue space $L^p(\Omega)$ with respect to $\mu$ is defined as the space of all (equivalence classes of) $\mu$-measurable functions $f$ on $\Omega$ such that $|f|^p$ is integrable. If $1\leq p <\infty$ then $L^p(\Omega)$ is a Banach algebra under the usual norm
$$
\|f\|_p=\left(\int_\Omega |f|^p\,d\mu\right)^{1/p}<\infty.
$$
Also for  $p=\infty$, $L^p(\Omega)$ is  the Banach space of all (equivalence classes of) essentially bounded  measurable functions $f$ on $\Omega$ with the norm $\|f\|_\infty=\mbox{esssup}|f|$. When $\mu$ is counting measure we denote $L^p(\Omega)$ by $\ell^p(\Omega)$.  

If $0<p<1$, it is known that $L^p(\Omega)$ is a complete metric space  with the metric
\[
 d_p(f,g)=\int_\Omega |f-g|^p\,d\mu.
\]
 We write $\tau_p$ for its topology and
\[
 q_p(f)=d_p(f,0)=\int_\Omega |f|^p\,d\mu.
\]
 Also, let
\[
 \Bzero=\left\{\varphi\in L^\infty(\Omega):
  \mu\big(\{x:|\varphi(x)|\geq\varepsilon\}\big)<\infty
  \text{ for every }\varepsilon>0\right\}.
\]
We equip $\Bzero$ with the essential-supremum norm and pointwise multiplication. This is a Banach subalgebra  of $L^\infty(\Omega)$.

To put our study in a suitable framework, we need to recall some definitions concerning the general strict topology presented in \cite{Khan2013}.
Recall that  an algebra $A$  with a topology $\tau$ is called a topological algebra if it is a topological vector space in which multiplication is separately continuous. A net $(e_\alpha)$ in a topological algebra $A$ is called a left approximate identity if, for all $a\in A$, $\lim_\alpha e_\alpha a=a$. Let $X$ be a topological vector space and $A$ a topological algebra. Then $X$ is called a topological left $A$-module if it is a left $A$-module and the module multiplication $(a,x)\mapsto a.x$ from $A\times X$ into $X$ is separately continuous. The essential part $X_e$ of a topological left $A$-module $X$ with $A$ having a left approximate identity $(e_\alpha)$, is defined as $X_e=\{ x\in X: e_\alpha.x\rightarrow x \mbox{in the topology} \tau \}$. It is clear that the linear subspace of $X$ spanned by $A.X=\{a.x: a\in A, x\in X\}$ is contained in $X_e$. 

Let us recall from \cite{KhanHom} the definition of strict topology in the general setting of topological module. Let $(X,\tau)$ be a topological left $A$-module, where $A$ is a topological algebra, and let $W=W_X$ be a base of $\tau$-neighbourhoods of zero in $X$. For any bounded set $D\subseteq A$ and $G\in W$, we set
$$
N(D, G)=\{ x\in X: a.x\in G \mbox{ for all } a\in D\}.
$$
The uniform topology $u$ (respectively, general strict topology $\beta$) on $X$ is defined as the linear topology which has a base of neighbourhood of zero consisting of all sets of the form $N(D, G)$, where $D$ is a bounded (respectively, finite) subsets of $A$ and $G\in W$. If $A$ has a two sided approximate identity $(e_\alpha)_\Lambda$, the compact-open topology $\kappa$ on $X$ is defined as above with $D$ being a finite subset of $\{ e_\alpha: \alpha\in\Lambda \}$.

Now, clearly,  for $0<p<1$, $L^p(\Omega)$ is a topological left $B_0(\Omega)$-module under the usual  pointwise product as the module multiplication.
 For $A\in\Sigma$ with $\mu(A)<\infty$, its  characteristic function, $\chi_A$,   belongs to $\Bzero$. The net $(e_A)$, where $e_A=\chi_A$, directed by inclusion over all finite-measure measurable sets, is a bounded two-sided approximate identity of $\Bzero$.  Note that in this case $L^p(\Omega)$ is faithful, that is, for each nonzero $f\in L^p(\Omega)$ there is a nonzero element $\varphi\in B_0(\Omega)$ such that $\varphi.f\neq 0$. For each $f\in X$, the sets
$E_n=\{|f|\geq1/n\}$ have finite measure and increase to
$\{f\ne0\}$ (in the sequel, the notation $\{f\ne0\}$ denotes the set $\{x\in \Omega : f(x)\neq 0\}$; other expressions are interpreted analogously). Hence
\[
 q_p(e_{E_n}f-f)
 =\int_{\Omega\setminus E_n}|f|^p\,d\mu\longrightarrow0.
\]
It follows that $X=L^p(\Omega)$ is an essential $B_0(\Omega)$-module:
\[
 X_e=\{f\in L^p(\Omega):e_Ef\to f\text{ in }\tau_p\}=X.
 \tag{2.3}
\]

 Translating into our context,   for $\varphi\in\Bzero$, we define
\[
 Q_\varphi(f)=\int_\Omega |\varphi f|^p\,d\mu,
\]
then the strict topology $\beta$ on $\Lp$ is the linear topology generated by the family of translation-invariant pseudometrics $Q_\varphi(f-g)$, $\varphi\in\Bzero$. Equivalently, a zero-neighbourhood base consists of finite intersections of sets
\[
 \{f:Q_\varphi(f)<\varepsilon\},\qquad \varphi\in\Bzero,\ \varepsilon>0.
\]
The compact-open topology $\kappa$ is generated by the pseudometrics
\[
 f\longmapsto q_A(f):=\int_A|f|^p\,d\mu,
 \qquad A\in\Sigma,\quad \mu(A)<\infty.
\]
The uniform topology $u$ associated with the $B_0(\Omega)$-module structure is generated by the $p$-homogeneous gauges
\[
 p_D(f)=\sup_{\varphi\in D}Q_\varphi(f),
 \qquad D\subseteq B_0(\Omega)\text{ norm bounded}.
\]
We have $\kappa\leq\beta\leq u\leq\tau_p$ and all these topologies are Hausdorff (see \cite{KhanStrict,KhanHom}); the equality $u=\tau_p$ is proved in Lemma~\ref{lem:uniform-equals-original}.

 We begin by a description of the neighbourhoods of zero in $\beta$-topology.

\begin{lemma}\label{lem:base}
A zero-neighbourhood base for $\beta$ is given by the sets
\[
 U((A_n),(a_n))=
 \bigcap_{n=1}^\infty\left\{f\in\Lp:
       \int_{A_n}|f|^p\,d\mu<a_n\right\},
 \tag{2.1}
\]
where $(A_n)$ is an increasing sequence of finite-measure measurable sets and $(a_n)$ is an increasing sequence of strictly positive real numbers tending to infinity.
\end{lemma}

\begin{proof}
First fix such sequences and put
\[
 \varphi=\sup_{n\geq1}a_n^{-1/p}\chi_{A_n}.
\]
The sets $A_n$ are increasing and $a_n\to\infty$. Hence, for every $\varepsilon>0$, the level set $\{\varphi\geq\varepsilon\}$ is contained in some $A_N$ and has finite measure. Thus $\varphi\in\Bzero$. For every $n$,
\[
 Q_\varphi(f)\geq a_n^{-1}\int_{A_n}|f|^p\,d\mu.
\]
Consequently $\{f:Q_\varphi(f)<1\}\subseteq U((A_n),(a_n))$.

Conversely, fix $\varphi\in\Bzero$ and $r>0$. Choose a positive number $a_1$ so small that
\[
 \norm{\varphi}_\infty^p a_1<r/2.
\]
Choose an increasing sequence $(a_n)$ with $a_n\to\infty$; for example, after choosing $a_1$, take $a_n=a_1+n-1$. For each $n\geq1$, the definition of $\Bzero$ allows us to choose a finite-measure set $A_n$, increasing after replacing each set by the union of its predecessors, such that
\[
 |\varphi|^p\leq \delta_n\quad\text{a.e. on }\Omega\setminus A_n,
 \qquad
 \delta_n a_{n+1}<r\,2^{-n-2}.
\]
This is possible because $\delta_n$ may be prescribed arbitrarily small before $A_n$ is chosen. If $f\in U((A_n),(a_n))$, then
\[
 \int_{A_1}|f\varphi|^p\,d\mu
 \leq \norm{\varphi}_\infty^p a_1<r/2.
\]
For $m\geq2$, on $A_m\setminus A_{m-1}$ we have
$|\varphi|^p\leq\delta_{m-1}$, and therefore
\[
 \int_{A_m\setminus A_{m-1}}|f\varphi|^p\,d\mu
 \leq \delta_{m-1}\int_{A_m}|f|^p\,d\mu
 <\delta_{m-1}a_m<r2^{-m-1}.
\]
On $\Omega\setminus\bigcup_n A_n$, the function $\varphi$ vanishes almost everywhere, since $\delta_n\to0$. Summing the estimates gives
\[
 Q_\varphi(f)<r/2+\sum_{m=2}^\infty r2^{-m-1}<r.
\]
Thus $U((A_n),(a_n))\subseteq\{f:Q_\varphi(f)<r\}$. For a finite family $\varphi_1,\ldots,\varphi_k$, apply this argument to $\varphi=\max_j|\varphi_j|$ and choose the radius to be the minimum of the prescribed radii. This proves the assertion.
\end{proof}

\begin{lemma}\label{lem:uniform-equals-original}
Let $(\Omega,\Sigma,\mu)$ be a measure space (not necessarily semifinite),
and $0<p<1$. Then for  the uniform module topology  $u$ and the  metric topology $\tau_p$ on $L^p(\Omega)$
we have $u=\tau_p$.
\end{lemma}

\begin{proof}
Recall that the uniform module topology is generated by
the sets
\[
M(D,G)=
\{f\in X:\varphi f\in G
\text{ for every }\varphi\in D\},
\]
where $D$ ranges over the bounded subsets of $A$ and
$G$ ranges over the $\tau_p$-neighborhoods of zero.

We first show that $u\subseteq\tau_p$. Let $D$ be a
bounded subset of $A$. There exists $C>0$ such that
\[
\|\varphi\|_\infty\leq C
\qquad(\varphi\in D).
\]
Consequently, for every $f\in X$,
\[
\sup_{\varphi\in D}Q_\varphi(f)
\leq C^p q_p(f).
\]
Thus, for every $\varepsilon>0$, the $\tau_p$-neighborhood
\[
\left\{f\in X:q_p(f)<\frac{\varepsilon}{C^p}\right\}
\]
is contained in
\[
\left\{f\in X:
\sup_{\varphi\in D}Q_\varphi(f)<\varepsilon\right\}.
\]
It follows that every basic uniform neighborhood of zero
contains a $\tau_p$-neighborhood of zero. Hence
$
u\subseteq\tau_p
$.

For the reverse inclusion, consider the closed unit ball
\[
D_1=\{\varphi\in A:\|\varphi\|_\infty\leq1\}.
\]
This is a bounded subset of $A$. We claim that, for every
$f\in X$,
\begin{equation}\label{eq:uniform-gauge}
\sup_{\varphi\in D_1}Q_\varphi(f)=q_p(f).
\end{equation}
The inequality
\[
\sup_{\varphi\in D_1}Q_\varphi(f)\leq q_p(f)
\]
is immediate.

To prove the reverse inequality, for each $n\in\mathbb N$
put
\[
A_n=\{\omega\in\Omega:|f(\omega)|>1/n\}.
\]
Since
\[
\mu(A_n)
\leq n^p\int_\Omega |f|^p\,d\mu<\infty,
\]
we have $\chi_{A_n}\in A$ and
$\|\chi_{A_n}\|_\infty\leq1$. Thus $\chi_{A_n}\in D_1$,
and therefore
\[
\sup_{\varphi\in D_1}Q_\varphi(f)
\geq Q_{\chi_{A_n}}(f)
=\int_{A_n}|f|^p\,d\mu.
\]
Since $(A_n)$ is an increasing sequence and
\[
\bigcup_{n=1}^{\infty}A_n
=\{\omega\in\Omega: f(\omega)\neq0\},
\]
the monotone convergence theorem gives
\[
\sup_{\varphi\in D_1}Q_\varphi(f)
\geq \lim_{n\to\infty}\int_{A_n}|f|^p\,d\mu
=q_p(f).
\]
This proves \eqref{eq:uniform-gauge}.

Consequently, the uniform topology contains the topology
induced by $q_p$, that is,
$
\tau_p\subseteq u$.
Combining the two inclusions, we obtain
$
u=\tau_p$.
\end{proof}

We give a coincideness of  the strict topology with compact-open topology on metric-bounded sets in the next result.

\begin{lemma}\label{thm:bounded}Let $(\Omega,\Sigma,\mu)$ be a (not necessarly semifinite) measure space,
and $0<p<1$. Then 
\begin{enumerate}
\item[(i)] A subset $M\subseteq\Lp$ is bounded for $\beta$ if and only if it is bounded for $\tau_p$, that is,
\[
 \sup_{f\in M}\int_\Omega|f|^p\,d\mu<\infty.
\]
\item[(ii)] On every $\tau_p$-bounded subset of $\Lp$, the topologies $\beta$ and $\kappa$ induce the same relative topology. In particular, a sequence $(f_n)$ converges to zero in $\beta$ if and only if it is $\tau_p$-bounded and converges to zero in $\kappa$.
\end{enumerate}
\end{lemma}

\begin{proof}
(i). Note that  every complete metrizable
TVS is ultrabarrelled in Khan's terminology
\cite[Chapter 1, p.~17]{Khan2013}.   Now the hypotheses of \cite[Theorem 10.1.4(i)]{Khan2013} are satisfied  
 for the topological left $B_0(\Omega)$-module $L^p(\Omega)$. 

(ii). This follows from    \cite[Theorem 10.1.4. (iii)]{Khan2013}.
\end{proof}

 We say that \(A\in\Sigma\) is a finite-measure carrier
for \(L^p(\Omega)\) if \(\mu(A)<\infty\) and every member of \(L^p(\Omega)\)
vanishes almost everywhere on \(\Omega\setminus A\).

\begin{proposition}\label{boudtau}
Let $0<p<1$, and let $(\Omega,\Sigma,\mu)$ be a semifinite
measure space.  Then the following conditions
are equivalent:
\begin{enumerate}
\item[(i)] $\beta=\tau_p$;
\item[(ii)] $X$ has a finite-measure carrier;
\item[(iii)] $\mu(\Omega)<\infty$.
\end{enumerate}
\end{proposition}

\begin{proof}
We first prove that (i) implies (ii). Suppose that
$\beta=\tau_p$. Since $q_p$ is continuous at zero with respect
to $\tau_p$, it is also continuous at zero with respect to
$\beta$. By the definition of the strict topology, there exist
\[
\varphi_1,\ldots,\varphi_n\in A
\quad\text{and}\quad \delta>0
\]
such that
\begin{equation}\label{eq:strict-neighborhood}
\max_{1\leq j\leq n}Q_{\varphi_j}(f)<\delta
\quad\Longrightarrow\quad q_p(f)<1.
\end{equation}

Put
\[
\psi=\max_{1\leq j\leq n}|\varphi_j|.
\]
Then $\psi\in A$, since, for every $\varepsilon>0$,
\[
\{\psi\geq\varepsilon\}
\subseteq
\bigcup_{j=1}^n\{|\varphi_j|\geq\varepsilon\},
\]
and the latter set has finite measure.

We claim that there exists $c>0$ such that
\begin{equation}\label{eq:psi-lower-bound}
\mu(\{\psi<c\})=0.
\end{equation}
Suppose otherwise. Then, for every $c>0$,
\[
\mu(\{\psi<c\})>0.
\]
By semifiniteness, for every $c>0$ there is a measurable set
\[
E_c\subseteq\{\psi<c\},
\qquad 0<\mu(E_c)<\infty.
\]
Define
\[
f_c=
\left(\frac{2}{\mu(E_c)}\right)^{1/p}\chi_{E_c}.
\]
Clearly, $f_c\in X$, and
\begin{equation}\label{eq:normalized-indicator}
q_p(f_c)=2.
\end{equation}
On the other hand, for each $j=1,\ldots,n$,
\[
\begin{aligned}
Q_{\varphi_j}(f_c)
&=\int_{E_c}|\varphi_j|^p
  \left(\frac{2}{\mu(E_c)}\right)\,d\mu\\
&\leq \frac{2c^p}{\mu(E_c)}\mu(E_c)\\
&=2c^p.
\end{aligned}
\]
Choose $c>0$ sufficiently small that $2c^p<\delta$.
Then
\[
\max_{1\leq j\leq n}Q_{\varphi_j}(f_c)<\delta.
\]
By \eqref{eq:strict-neighborhood}, we obtain
$q_p(f_c)<1$, contradicting \eqref{eq:normalized-indicator}.
This proves \eqref{eq:psi-lower-bound}.

Now let
\[
F=\{\omega\in\Omega:\psi(\omega)\geq c\}.
\]
Since $\psi\in A$, we have $\mu(F)<\infty$. Moreover,
\eqref{eq:psi-lower-bound} gives
\[
\mu(\Omega\setminus F)=0.
\]
Thus $F$ is a finite-measure carrier of $X$, proving (ii).

Next, suppose that (ii) holds, and let $F\in\Sigma$ be a
finite-measure carrier of $X$. Then
\[
\mu(F)<\infty,\qquad
f=\chi_F f\quad(f\in X).
\]
In particular, $\chi_F\in A$, and
\[
Q_{\chi_F}(f)=q_p(f)
\qquad(f\in X).
\]
It follows that $\tau_p$ is no stronger than $\beta$.
Conversely, for every $\varphi\in A$,
\[
Q_\varphi(f)
\leq \|\varphi\|_\infty^p q_p(f),
\qquad f\in X.
\]
Hence every defining seminorm of the strict topology is
$\tau_p$-continuous, and therefore $\beta$ is no stronger
than $\tau_p$. Consequently,
$
\beta=\tau_p
$,
which proves (i).

Finally, we show that (ii) and (iii) are equivalent.
If $\mu(\Omega)<\infty$, then $\Omega$ itself is a
finite-measure carrier, so (iii) implies (ii).

Conversely, suppose that $F$ is a finite-measure carrier and
that
\[
\mu(\Omega\setminus F)>0.
\]
By semifiniteness, there exists a measurable set
\[
E\subseteq\Omega\setminus F,
\qquad 0<\mu(E)<\infty.
\]
Then $\chi_E\in L^p(\Omega,\mu)$, but $\chi_E$ does not
vanish almost everywhere outside $F$, contradicting the
fact that $F$ is a carrier. Thus
\[
\mu(\Omega\setminus F)=0,
\]
and hence
\[
\mu(\Omega)=\mu(F)<\infty.
\]
This proves (iii), and completes the proof.
\end{proof}

\begin{remark}\label{rem:sigma}
The assertion that $\beta=\tau_p$ whenever $\mu$ is $\sigma$-finite is false. For example, if $\Omega=\mathbb N$ with counting measure, then $\Lp=\ell^p(\mathbb N)$ and $\Bzero=c_0(\mathbb N)$. The strict topology is strictly weaker than the $\ell^p$ metric topology: the unit vectors $e_n$ converge to zero in $\beta$, because $Q_\varphi(e_n)=|\varphi(n)|^p\to0$ for every $\varphi\in c_0$, but $q_p(e_n)=1$ for all $n$.
\end{remark}

\section{Completeness and the Dual of $(L^p(\Omega,\mu),\beta)$}

We aim to demontrate that the strict topology is complete under a mild condition and determine its topological dual. Let us recall that a measure space is \emph{localizable} if it is semifinite and its measure algebra is Dedekind complete; equivalently, every family of measurable sets has an essential supremum. It worth to recall that  every $\sigma$-finite measure space is localizable (Fremlin \cite[211L(c)--(d)]{Fremlin}).

We need to recall some terminology from \cite{Khan2013}. Let $E$ and $X$ be topological left $A$-modules, where $E$ and $X$ are topological vector spaces and $A$ is a topological algebra. Then a mapping $T: E\longrightarrow X$ is called an $A$-module homomorphism if $T(a\cdot x)=a\cdot T(x)$ for all $a\in A$ and $x\in E$. By $\operatorname{Hom}_A(E,X)$ we denote the vector space of all continuous linear left $A$-module homomorphisms of $E$ into $X$.

\begin{lemma}\label{lem:surjectivity}
Let $(\Omega,\Sigma,\mu)$ be a localizable measure
space and let $0<p<1$. Then the canonical map
\[
\mu:L^p(\Omega,\mu)\longrightarrow\operatorname{Hom}_{B_0(\Omega)}(B_0(\Omega),L^p(\Omega,\mu)),
\qquad
\mu(f)=R_f,
\]
where $R_f(a)=af$, is surjective.
\end{lemma}

\begin{proof}
Let
\[
T\in\operatorname{Hom}_{B_0(\Omega)}(B_0(\Omega),L^p(\Omega,\mu)).
\]
For every measurable set $E$ of finite measure, put
\[
f_E=T(\chi_E)\in L^p(\Omega).
\]
Since $T$ is an $B_0(\Omega)$-module homomorphism,
\[
f_E=\chi_E T(\chi_E)=\chi_E f_E.
\]
Thus $f_E$ vanishes almost everywhere outside $E$.

Moreover, if $E$ and $F$ are finite-measure sets, then
\[
\chi_{E\cap F}f_E
=T(\chi_{E\cap F})
=\chi_{E\cap F}f_F.
\]
Hence the family $(f_E)$ is compatible on intersections.

By localizability, the compatible family of measurable
functions $(f_E)$ admits a measurable gluing. Thus there
exists a measurable function $f$ on $\Omega$ such that
\[
\chi_E f=f_E
\quad\text{a.e. for every }E\in\Sigma
\text{ with }\mu(E)<\infty.
\]

We next show that $f\in L^p(\Omega)$.

Since $T$ is continuous, there exists $\delta>0$ such that
\[
\|a\|_\infty<\delta
\quad\Longrightarrow\quad
\int_\Omega |T(a)|^p\,d\mu<1.
\]
Choose $t$ with $0<t<\delta$. For every finite-measure
set $E$, linearity gives
\[
T(t\chi_E)=tT(\chi_E)=t f_E.
\]
Consequently,
\[
t^p\int_E|f|^p\,d\mu
=\int_\Omega|T(t\chi_E)|^p\,d\mu<1.
\]
Therefore
\[
\sup_{\mu(E)<\infty}\int_E|f|^p\,d\mu
\leq t^{-p}<\infty.
\]
Since the measure space is semifinite, it follows that
\[
\int_\Omega|f|^p\,d\mu
=
\sup_{\mu(E)<\infty}\int_E|f|^p\,d\mu
<\infty.
\]
Thus $f\in L^p(\Omega,\mu)$.

Finally, let $a\in B_0(\Omega)$. Since $(\chi_E)$ is an approximate
identity of $B_0(\Omega)$,
\[
a\chi_E\longrightarrow a
\quad\text{in }B_0(\Omega).
\]
By continuity of $T$,
\[
T(a\chi_E)\longrightarrow T(a)
\quad\text{in }L^p(\Omega,\mu).
\]
On the other hand, the module homomorphism property yields
\[
T(a\chi_E)=aT(\chi_E)=a\chi_E f.
\]
Since multiplication by $a\in L^\infty(\Omega)$ is
continuous on $L^p(\Omega)$, we obtain
\[
a\chi_E f\longrightarrow af
\quad\text{in }L^p(\Omega,\mu).
\]
Uniqueness of limits gives
\[
T(a)=af=R_f(a).
\]
Hence $T=R_f=\mu(f)$, proving that $\mu$ is onto.
\end{proof}

\begin{theorem}\label{thm:complete-localizable}
Let $(\Omega,\Sigma,\mu)$ be a localizable measure
space and let $0<p<1$. Then
$L^p(\Omega,\mu)$, equiped with the strict topology $\beta$,
is complete.
\end{theorem}

\begin{proof}
Note that  the essential part of  $L^p(\Omega,\mu)$, $L^p(\Omega,\mu)_e$, is equal to $L^p(\Omega,\mu)$ and,  by Lemma~\ref{lem:surjectivity}, the canonical map
\[
\mu:L^p(\Omega,\mu)\longrightarrow\operatorname{Hom}_{B_0(\Omega)}(B_0(\Omega),L^p(\Omega,\mu)_e),
\qquad
\mu(f)=R_f,
\]
is surjective. Now, all the hypotheses of   
\cite[Theorem~6]{KhanStrict} are therefore satisfied. It follows
that the general strict topology $\beta$ on $L^p(\Omega,\mu)$ is
complete.
\end{proof}

We now identify the continuous dual for an arbitrary measure space.
Let \(I\) be the set of equivalence classes, modulo null sets, of atoms
\(A_i\in\Sigma\) having finite positive measure (The set $A\in \Sigma$ is called an atom of the measure $\mu$
if $\mu(A)> 0$ and every set $B \subseteq A$ from  $\Sigma$ has measure either $0$ or $\mu(A)$). Distinct members of
\(I\) are disjoint modulo null sets. Write
$
 m_i=\mu(A_i)\in(0,\infty)
$.
Every \(f\in L^p(\Omega,\mu)\) is almost everywhere constant on each
\(A_i\) (see \cite{nel}); denote this value by \(f_i\), and put
$
 x_i(f)=m_i^{1/p}f_i
$.
Only countably many \(x_i(f)\) are nonzero, and
\[
 \sum_{i\in I}|x_i(f)|^p\leq
 \int_\Omega |f|^p\,d\mu.
\]
Here and below, a sum over an arbitrary index set is the supremum of
its finite partial sums.

Define
\begin{equation}
 c_0(I,m)=\left\{a=(a_i)_{i\in I}:
 \sup_{i\in I}|a_i|<\infty,\quad
 \sum_{\{i\in I:\,|a_i|\geq\varepsilon\}}m_i<\infty
 \text{ for every }\varepsilon>0\right\}.
 \label{eq:atomic-c0}
\end{equation}
The level-set condition implies that every \(a\in c_0(I,m)\) has at
most countable support.

The following lemma is an elementary observation.
\begin{lemma}\label{lem:dual-bound}
A linear functional \(F\) on \((L^p(\Omega,\mu),\beta)\) is continuous
if and only if there are \(\varphi\in B_0(\Omega)\) and \(C>0\) such that
\[
 |F(f)|\leq C Q_\varphi(f)^{1/p}
 =C\left(\int_\Omega|\varphi f|^p\,d\mu\right)^{1/p}
 \qquad(f\in L^p(\Omega,\mu)).
 \label{eq:dual-bound}
\]
\end{lemma}

We are now ready to determine the dual space of  $(L^p(\Omega,\mu), \beta)$.

\begin{theorem}\label{thm:dual}
Let \((\Omega,\Sigma,\mu)\) be an arbitrary measure space and
\(0<p<1\). For \(a=(a_i)_{i\in I}\in c_0(I,m)\), define
\begin{equation}
 \Lambda_a(f)=\sum_{i\in I}a_i m_i^{1/p}f_i.
 \label{eq:dual-functional}
\end{equation}
Then the series in \eqref{eq:dual-functional} is absolutely convergent for every
\(f\in L^p(\Omega,\mu)\), and the map
\[
 a\longmapsto\Lambda_a
\]
is a linear bijection from \(c_0(I,m)\) onto
\((L^p(\Omega,\mu),\beta)^*\). Thus
$
 (L^p(\Omega,\mu),\beta)^*\cong c_0(I,m)
 \label{eq:dual-identification}
$.
In particular, the continuous dual is zero if and only if there are
no finite positive-measure atoms.
\end{theorem}

\begin{proof}
We first show that \(\Lambda_a\) is well-defined and continuous.
For \(0<p<1\), every countable family \((z_i)\) satisfies
\[
 \sum_i|z_i|\leq\left(\sum_i|z_i|^p\right)^{1/p}.
\]
Consequently,
\[
 \sum_i|a_i x_i(f)|
 \leq \|a\|_\infty
       \left(\sum_i|x_i(f)|^p\right)^{1/p}<\infty.
\]
Thus the series in \eqref{eq:dual-functional} converges absolutely.

The level-set condition in \eqref{eq:atomic-c0} shows that the support of \(a\)
is countable. Define \(\varphi_a\) to equal \(|a_i|\) on \(A_i\)
for each \(i\) with \(a_i\ne0\), and to be zero elsewhere.
This is a well-defined measurable function modulo null sets.
The two conditions in \eqref{eq:atomic-c0} imply that
\(\varphi_a\in B_0(\Omega)\). Since
\[
\begin{aligned}
 |\Lambda_a(f)|
 &\leq\sum_i|a_i|\,|x_i(f)|\\
 &\leq\left(\sum_i|a_i|^p|x_i(f)|^p\right)^{1/p}
 =Q_{\varphi_a}(f)^{1/p},
\end{aligned}
\]
the functional \(\Lambda_a\) is \(\beta\)-continuous.

Conversely, let \(F\in(L^p(\Omega,\mu),\beta)^*\). By
Lemma~\ref{lem:dual-bound}, choose \(\varphi\in B_0(\Omega)\)
and \(C>0\) such that
\begin{equation}
 |F(f)|\leq C Q_\varphi(f)^{1/p}
 \qquad(f\in L^p(\Omega,\mu)).
 \label{eq:dual-estimate}
\end{equation}
We show first that \(F\) vanishes on every \(L^p\)-function supported
on a measurable nonatomic set.

Let \(E\) be a finite-measure subset of such a set, and define
\[
 \nu(B)=\int_B|\varphi|^p\,d\mu,\qquad B\subseteq E.
\]
The measure \(\nu\) is finite and nonatomic on \(E\). If
\(\nu(E)=0\), \eqref{eq:dual-estimate} gives \(F(\chi_E)=0\). If \(\nu(E)>0\),
nonatomicity permits, for each positive integer \(n\), a measurable
partition
\[
 E=E_{n,1}\cup\cdots\cup E_{n,n}
 \quad\text{modulo null sets},\qquad
 \nu(E_{n,k})=\frac{\nu(E)}{n}.
\]
Each \(E_{n,k}\) has finite \(\mu\)-measure. By linearity and \eqref{eq:dual-estimate},
\[
\begin{aligned}
 |F(\chi_E)|
 &\leq\sum_{k=1}^n|F(\chi_{E_{n,k}})|\\
 &\leq C\sum_{k=1}^n\nu(E_{n,k})^{1/p}
 =C\nu(E)^{1/p}n^{\,1-1/p}\longrightarrow0.
\end{aligned}
\]
Hence \(F(\chi_E)=0\). Now let \(g\in L^p\) be supported on the
nonatomic set. Its support is $\sigma$-finite by the level-set
argument below. Truncating $g$ in magnitude and restricting it to
an increasing finite-measure cover of its support approximates it
in the $L^p$ metric by finite linear combinations of indicators
of finite-measure subsets of the nonatomic set. Since the
$L^p$-metric topology is finer than $\beta$, continuity of
$F$ gives $F(g)=0$.

For each \(i\in I\), let
\[
 e_i=m_i^{-1/p}\chi_{A_i},\qquad a_i=F(e_i).
\]
The function \(\varphi\) is almost everywhere constant in absolute
value on \(A_i\); denote this value by \(\varphi_i\). Applying \eqref{eq:dual-estimate}
to \(e_i\) gives
\[
 |a_i|\leq C\varphi_i.
\]
It follows that \(a\) is bounded. Moreover, for every
\(\varepsilon>0\),
\[
 \sum_{\{i:\,|a_i|\geq\varepsilon\}}m_i
 \leq
 \sum_{\{i:\,C\varphi_i\geq\varepsilon\}}m_i<\infty,
\]
because \(\varphi\in B_0(\Omega)\). Thus \(a\in c_0(I,m)\).

It remains to show that \(F(f)=\Lambda_a(f)\) for arbitrary
\(f\in L^p(\Omega,\mu)\). Put \(S=\{x:f(x)\ne0\}\), modulo null
sets. It is known that this set is \(\sigma\)-finite. Only countably many pairwise disjoint finite-measure atoms can
meet \(S\) in positive measure. Indeed, on each finite-measure
set in a countable cover of \(S\), there can be only countably
many disjoint positive-measure atoms. Let \(S_a\) be the union
of these atoms. The restriction of \(f\) to \(S_a\) is its atomic
part; finite sums of the corresponding \(f_i\chi_{A_i}\) converge
to it in the \(L^p\) metric. The residual support \(S\setminus S_a\)
contains no atom and is therefore nonatomic. By the preceding
paragraph, \(F\) vanishes on the restriction of \(f\) to this
residual set.

Since convergence in the \(L^p\) metric implies convergence in
\(\beta\), continuity of \(F\) on the finite atomic partial sums
gives
\[
 F(f)=\sum_{i\in I}F(e_i)x_i(f)
     =\sum_{i\in I}a_i m_i^{1/p}f_i
     =\Lambda_a(f).
\]
The series is absolutely convergent by the first part of the proof.
Finally, if \(\Lambda_a=0\), evaluation at \(e_i\) gives \(a_i=0\)
for every \(i\), proving uniqueness.
\end{proof}

\begin{corollary}\label{cor:dual-examples}
The following special cases hold.
\begin{enumerate}
\item If \(\mu\) is nonatomic, then
\((L^p(\Omega,\mu),\beta)^*=\{0\}\).
\item If the set $I$ of finite-measure atoms is finite, the dual is
finite-dimensional.
\item If \(\mu(\Omega)<\infty\) and the measure is purely atomic
with infinitely many atoms, then \(c_0(I,m)=\ell^\infty(I)\);
hence the continuous dual is \(\ell^\infty(I)\) in the normalized
coordinates \(x_i(f)=m_i^{1/p}f_i\).
\end{enumerate}
\end{corollary}

\begin{proof}
The first two assertions follow directly from Theorem~\ref{thm:dual}.
For the third, boundedness of \(a\) is the only restriction in
\eqref{eq:atomic-c0}, because
\(\sum_{i\in I}m_i=\mu(\Omega)<\infty\).
\end{proof}

\begin{proposition}\label{prop:strong-dual}
Under the identification in Theorem~\ref{thm:dual}, the strong dual
topology (uniform convergence on \(\beta\)-bounded subsets of
\(L^p(\Omega,\mu)\)) is generated by the seminorms
\begin{equation}
 P_C(a)=\sup_{f\in C}
 \left|\sum_{i\in I}a_i m_i^{1/p}f_i\right|,
 \label{eq:strong-dual-seminorm}
\end{equation}
where \(C\) ranges over all sets satisfying
\[
 \sup_{f\in C}\int_\Omega|\varphi f|^p\,d\mu<\infty
 \qquad\text{for every }\varphi\in B_0(\Omega).
 \label{eq:bounded-criterion}
\]
Equivalently, by Theorem~\ref{thm:bounded}, \(C\) ranges over the
$\tau_p$-bounded sets.
\end{proposition}

\begin{proof}
By  Theorem~\ref{thm:bounded}  the \(\beta\)-bounded sets
are exactly  the $\tau_p$-bounded sets. By definition, the strong dual topology is uniform convergence
on these sets. Substitution of the representation in
Theorem~\ref{thm:dual} gives \eqref{eq:strong-dual-seminorm}. These quantities are finite:
if \(C\) is \(\beta\)-bounded, then
\(\sup_{f\in C}Q_{\varphi_a}(f)<\infty\), and
\[
 P_C(a)\leq
 \sup_{f\in C}Q_{\varphi_a}(f)^{1/p}<\infty.
\]
\end{proof}

\begin{remark}
For counting measure on an arbitrary set $I$,  the strict dual of $\ell^p(I)$ is $c_0(I)$ under the natural pairing. Note that $ (\ell^p(I),\tau_p)'=\ell^\infty(I)$; see \cite{Day1940}.  
\end{remark}

\section{Local convexity of the strict topology}

Motivated by  \cite{Day1940},  we now consider the convexity of  $(L^p(\Omega,\mu),\beta)$ when $0<p<1$.
We first establish two measure-theoretic and topological
lemmas that will be used in the proof of the main theorem. The proof of the first lemma is straightforward and is therefore omitted.

\begin{lemma}
\label{lem:disjoint-unit}
If $\mu$ is semifinite and $\mu(\Omega)=\infty$, then
there exist pairwise disjoint measurable sets $(E_n)_{n\geq1}$
such that
\[
1\leq\mu(E_n)<\infty
\qquad(n\geq1).
\]
\end{lemma}

\begin{lemma}
\label{lem:strict-ellp-subspace}
Let $\mu$ be semifinite with $\mu(\Omega)=\infty$, and
choose $(E_n)$ as in Lemma~\ref{lem:disjoint-unit}.
Define
\[
J:\ell^p(\mathbb N)\longrightarrow L^p(\Omega,\mu)
\]
by
\[
J(x)=\sum_{n=1}^\infty
x_n\mu(E_n)^{-1/p}\chi_{E_n},
\qquad x=(x_n)\in\ell^p(\mathbb N).
\]
Then $
X_0=J(\ell^p(\mathbb N))
$
is a closed subspace of $(L^p(\Omega,\mu),\beta)$.
Moreover, under the identification of $X_0$ with
$\ell^p(\mathbb N)$ induced by $J$, the topology
induced by $\beta$ is precisely the topology generated by
the gauges
\[
q_a(x)=\sum_{n=1}^\infty |a_nx_n|^p,
\qquad a=(a_n)\in c_0(\mathbb N).
\tag{6.3}
\]
\end{lemma}

\begin{proof}
We first note that $J$ is well-defined. Indeed, since
the sets $E_n$ are pairwise disjoint,
\[
\begin{aligned}
q_p(J(x))
&=\sum_{n=1}^\infty
 |x_n|^p\mu(E_n)^{-1}\mu(E_n)\\
&=\sum_{n=1}^\infty |x_n|^p<\infty.
\end{aligned}
\]
In particular,
\[
q_p(J(x))=q_p^{\ell^p}(x),
\]
so $J$ is an isometric linear embedding with respect
to the usual $p$-metrics.

We next determine the topology induced by $\beta$.
For $\varphi\in B_0(\Omega,\mu)$, define
\[
a_n(\varphi)=
\left(
\frac{1}{\mu(E_n)}
\int_{E_n}|\varphi|^p\,d\mu
\right)^{1/p}.
\]
We claim that $a(\varphi)\in c_0(\mathbb N)$.

To see this, fix $\varepsilon>0$ and put
\[
F_\varepsilon=\{\omega\in\Omega:
|\varphi(\omega)|\geq\varepsilon\}.
\]
By the definition of $B_0(\Omega,\mu)$,
$\mu(F_\varepsilon)<\infty$. Splitting the integral
over $E_n\setminus F_\varepsilon$ and
$E_n\cap F_\varepsilon$, we obtain
\[
\begin{aligned}
a_n(\varphi)^p
&\leq \varepsilon^p+
\frac{\|\varphi\|_\infty^p
      \mu(E_n\cap F_\varepsilon)}
     {\mu(E_n)}\\
&\leq \varepsilon^p+
\|\varphi\|_\infty^p\mu(E_n\cap F_\varepsilon),
\end{aligned}
\]
where we have used $\mu(E_n)\geq1$.
Since the sets $E_n\cap F_\varepsilon$ are pairwise
disjoint and
\[
\sum_{n=1}^\infty
\mu(E_n\cap F_\varepsilon)
\leq\mu(F_\varepsilon)<\infty,
\]
we have
\[
\mu(E_n\cap F_\varepsilon)\longrightarrow0.
\]
It follows that
\[
\limsup_{n\to\infty}a_n(\varphi)^p
\leq\varepsilon^p.
\]
As $\varepsilon>0$ is arbitrary, we conclude that
$a_n(\varphi)\to0$. Thus $a(\varphi)\in c_0$.

For $x\in\ell^p(\mathbb N)$, disjointness of the sets
$E_n$ gives
\[
\begin{aligned}
Q_\varphi(J(x))
&=\sum_{n=1}^\infty
 |x_n|^p\mu(E_n)^{-1}
 \int_{E_n}|\varphi|^p\,d\mu\\
&=\sum_{n=1}^\infty
 |a_n(\varphi)x_n|^p\\
&=q_{a(\varphi)}(x).
\end{aligned}
\]
Consequently, every generator of the topology induced
by $\beta$ on $X_0$ corresponds to a gauge $q_a$
with $a\in c_0(\mathbb N)$.

Conversely, let $a=(a_n)\in c_0(\mathbb N)$ and define
\[
\varphi_a=\sum_{n=1}^\infty a_n\chi_{E_n}.
\]
Since the sets $E_n$ are pairwise disjoint and
$a_n\to0$, the function $\varphi_a$ is bounded.
Moreover, for every $\varepsilon>0$,
\[
\{\omega:|\varphi_a(\omega)|\geq\varepsilon\}
=
\bigcup_{\{n:|a_n|\geq\varepsilon\}}E_n.
\]
The union on the right is finite, and each $E_n$
has finite measure. Hence
$\varphi_a\in B_0(\Omega,\mu)$. By the preceding
calculation,
\[
Q_{\varphi_a}(J(x))=q_a(x).
\]
This proves that the topology induced by $\beta$ on
$X_0$ is exactly the topology generated by the gauges
in (6.3).

It remains to prove that $X_0$ is $\beta$-closed.
Let $(J(x^\alpha))_\alpha$ be a net in $X_0$
converging in $\beta$ to some $f\in L^p(\Omega,\mu)$.
For every $n$, since $\chi_{E_n}\in B_0(\Omega,\mu)$,
we have
\[
Q_{\chi_{E_n}}(J(x^\alpha)-f)\longrightarrow0.
\]
Equivalently,
\[
\int_{E_n}|J(x^\alpha)-f|^p\,d\mu
\longrightarrow0.
\]
Thus the restrictions of $J(x^\alpha)$ to $E_n$
converge in $L^p(E_n)$ to the restriction of $f$.
Each $J(x^\alpha)$ is constant almost everywhere
on $E_n$. Since the subspace of constant functions
is closed in $L^p(E_n)$, it follows that $f$ is
constant almost everywhere on each $E_n$.

Put
$
E=\bigcup_{n=1}^\infty E_n 
$.
We show that $f=0$ almost everywhere on
$\Omega\setminus E$. Let $F$ be any measurable
subset of $\Omega\setminus E$ with finite measure.
Since $\chi_F\in B_0(\Omega,\mu)$ and
$J(x^\alpha)=0$ almost everywhere on $F$, convergence
in $\beta$ gives
\[
\int_F|f|^p\,d\mu
=
\lim_\alpha\int_F|J(x^\alpha)-f|^p\,d\mu
=0.
\]
By semifiniteness, this implies that $f=0$ almost
everywhere on $\Omega\setminus E$.

Therefore there are scalars $c_n$ such that
\[
f=\sum_{n=1}^\infty c_n\chi_{E_n}
\quad\text{almost everywhere}.
\]
Since $f\in L^p(\Omega,\mu)$,
$
\sum_{n=1}^\infty |c_n|^p\mu(E_n)<\infty
$.
Setting
$
x_n=c_n\mu(E_n)^{1/p}
$,
we obtain $x=(x_n)\in\ell^p(\mathbb N)$ and
$f=J(x)$. Hence $f\in X_0$, proving that $X_0$
is $\beta$-closed.
\end{proof}

\begin{lemma}
\label{lem:strict-ellp-nonlc}
The topology on $\ell^p(\mathbb N)$ generated by
the gauges
\[
q_a(x)=\sum_{n=1}^\infty |a_nx_n|^p,
\qquad a\in c_0(\mathbb N),
\]
is not locally convex.
\end{lemma}

\begin{proof}
Choose
\[
a_n=\frac{1}{\log(n+1)},\qquad n\geq1.
\]
Then $a=(a_n)\in c_0(\mathbb N)$ and $a_n>0$ for
every $n$. Consider the neighbourhood of zero
$
U=\{x\in\ell^p:q_a(x)<1\}
$.
Suppose, towards a contradiction, that there exists
a convex neighbourhood $V$ of zero such that
$
V\subseteq U
$.

Since the topology is generated by the gauges $q_b$,
where $b\in c_0(\mathbb N)$, there are finitely many
sequences $b^{(1)},\ldots,b^{(m)}\in c_0(\mathbb N)$
and positive numbers $\delta_1,\ldots,\delta_m$ such
that
\[
\bigcap_{j=1}^m
\{x:q_{b^{(j)}}(x)<\delta_j\}
\subseteq V.
\]
Put
\[
b_n=\max_{1\leq j\leq m}|b_n^{(j)}|,
\qquad
\delta=\min_{1\leq j\leq m}\delta_j.
\]
Then $b\in c_0(\mathbb N)$, and
$
W:=\{x:q_b(x)<\delta\}\subseteq V$

If $b_n=0$ for some $n$, then every scalar multiple
of the $n$th unit vector $e_n$ belongs to $W$.
This contradicts $V\subseteq U$, since $a_n>0$.
Thus $b_n>0$ for every $n$.

Since $b\in c_0(\mathbb N)$, there exists $N_0$
such that
\[
0<b_n\leq1
\qquad(n\geq N_0).
\]
Set
$
t=\left(\frac{\delta}{2}\right)^{1/p}
$.
For every $n\geq N_0$, define
$
x^{(n)}=\frac{t}{b_n}e_n
$.
Then
\[
q_b(x^{(n)})=t^pb_n^{-p}b_n^p
=\frac{\delta}{2}<\delta,
\]
so $x^{(n)}\in W\subseteq V$.

By convexity of $V$, for every $N\geq1$ the vector
\[
y_N=\frac1N\sum_{n=N_0}^{N_0+N-1}x^{(n)}
\]
belongs to $V$. On the other hand,
\[
\begin{aligned}
q_a(y_N)
&=\frac{t^p}{N^p}
  \sum_{n=N_0}^{N_0+N-1}
  \left(\frac{a_n}{b_n}\right)^p\\
&\geq
\frac{\delta}{2N^p}
  \sum_{n=N_0}^{N_0+N-1}
  \frac{1}{\log(n+1)^p},
\end{aligned}
\]
where we have used $b_n\leq1$.

For sufficiently large $N$, the last expression
is bounded below by
$
C\frac{N^{1-p}}{\log(N+N_0+1)^p}
$
for some constant $C>0$ independent of $N$.
Since $0<p<1$, this quantity tends to infinity.
Consequently, for sufficiently large $N$,
$
q_a(y_N)\geq1
$,
which contradicts $y_N\in V\subseteq U$.

Thus no convex neighbourhood of zero can be
contained in $U$. Hence the topology is not
locally convex.
\end{proof}

\begin{theorem}
\label{thm:localconvex}
Let $(\Omega,\Sigma,\mu)$ be a localizable measure
space and let $0<p<1$. Then
$
(L^p(\Omega,\mu),\beta)
$ is locally convex 
 $
\dim L^p(\Omega,\mu)<\infty$.
\end{theorem}

\begin{proof}
Suppose first that $L^p(\Omega,\mu)$ is
finite-dimensional. Since $\beta$ is a Hausdorff
vector topology, it coincides with the unique
Hausdorff vector topology on a finite-dimensional
vector space. Therefore $(L^p(\Omega,\mu),\beta)$
is locally convex.

Conversely, suppose that $L^p(\Omega,\mu)$ is
infinite-dimensional. We distinguish two cases.

\medskip
\noindent
\textbf{Case 1: $\mu(\Omega)<\infty$.}

In this case, $1\in B_0(\Omega,\mu)$, and hence
$
Q_1(f)=q_p(f) 
$.
Moreover, for every $\varphi\in B_0(\Omega,\mu)$,
$
Q_\varphi(f)\leq
\|\varphi\|_\infty^p q_p(f)
$.
It follows that $\beta=\tau_p$.

By Day's theorem, for $0<p<1$ the space
$(L^p(\Omega,\mu),\tau_p)$ is locally convex if
and only if it is finite-dimensional
\cite{Day1940}. Since $L^p(\Omega,\mu)$ is assumed
infinite-dimensional, $(L^p(\Omega,\mu),\beta)$
is not locally convex.

\medskip
\noindent
\textbf{Case 2: $\mu(\Omega)=\infty$.}

By Lemma~\ref{lem:disjoint-unit}, there exist
pairwise disjoint measurable sets $(E_n)_{n\geq1}$
such that
$
1\leq\mu(E_n)<\infty
$.
Lemma~\ref{lem:strict-ellp-subspace} shows that
$L^p(\Omega,\mu)$ contains a $\beta$-closed
subspace whose induced topology is precisely the
topology on $\ell^p(\mathbb N)$ generated by
the gauges
\[
q_a(x)=\sum_{n=1}^\infty |a_nx_n|^p,
\qquad a\in c_0(\mathbb N).
\]
By Lemma~\ref{lem:strict-ellp-nonlc}, this subspace
is not locally convex. It
follows that $(L^p(\Omega,\mu),\beta)$ cannot be
locally convex. This completes the proof.
\end{proof}

\section{Metrizability, barrelledness, and bornologicality}

In this section we settle the  metrizability, barrelledness, and  bornologicality of $L^p(\Omega)$ under the strict topology.
 We use the non-locally convex notions of barrelledness and
bornologicality introduced by Adasch, Ernst and Keim
\cite{AdaschErnstKeim1978}. In particular, these notions are
formulated in terms of strings rather than individual barrels.

\begin{definition} 
\label{def:AEK-strings}
Let $E$ be a topological vector space. A sequence
$\mathcal U=(U_n)_{n\in\mathbb N}$ of subsets of $E$ is called
a \emph{string} if, for every $n\in\mathbb N$,
\begin{enumerate}
    \item $U_n$ is balanced;
    \item $U_n$ is absorbing;
    \item
 $
        U_{n+1}+U_{n+1}\subseteq U_n
  $.
\end{enumerate}

A string $\mathcal U=(U_n)$ is called
\begin{enumerate}
    \item \emph{closed} if each $U_n$ is closed;
    \item \emph{topological} if each $U_n$ is a neighbourhood
          of zero;
    \item \emph{bornivorous} if each $U_n$ absorbs every
          bounded subset of $E$.
\end{enumerate}
Here, a set $U$ absorbs a set $M$ if there is a scalar
$t>0$ such that $M\subseteq tU$.

The space $E$ is called \emph{barrelled} in the sense of
Adasch--Ernst--Keim (AEK for short) if every closed string in $E$ is
topological. It is called \emph{bornological} in the same
sense if every bornivorous string in $E$ is topological.
\end{definition}

\begin{theorem}
\label{thm:barrelled-strict}
Let $(\Omega,\Sigma,\mu)$ be a semifinite measure space and
let $0<p<1$. Then the strict-topology space $(L^p(\Omega,\Sigma,\mu),\beta)$ is
barrelled in the sense of AEK if and only if
$
    \mu(\Omega)<\infty
$.
\end{theorem}

\begin{proof}
Suppose first that $\mu(\Omega)<\infty$. By
Proposition~\ref{boudtau}, $\beta=\tau_p$.
The space $(L^p(\Omega,\Sigma,\mu),\tau_p)$ is a complete
metrizable topological vector space; that is, it is an
$F$-space. In particular, it is a Baire space. By the Baire-space theorem for strings in the
Adasch--Ernst--Keim theory, every closed string in a
Baire topological vector space is topological
\cite[Section~6]{AdaschErnstKeim1978}. Hence $(L^p(\Omega,\Sigma,\mu),\beta)$
is barrelled in the AEK sense.

Now suppose that $\mu(\Omega)=\infty$. Choose a sequence
of positive numbers $(a_n)$ such that
\[
    2a_{n+1}\leq a_n
    \qquad(n\in\mathbb N);
\]
for example, take $a_n=2^{-n}$. Define
\[
    U_n=\{f\in L^p(\Omega,\Sigma,\mu):q_p(f)\leq a_n\},
    \qquad n\in\mathbb N.
\]
We show that $\mathcal U=(U_n)$ is a closed string which
is not topological.

First, each $U_n$ is balanced, since
\[
    q_p(\lambda f)=|\lambda|^p q_p(f)
    \qquad(\lambda\in\mathbb K,\ f\in L^p(\Omega,\Sigma,\mu)).
\]
It is absorbing because, for every $f\in L^p(\Omega,\Sigma,\mu)$, a sufficiently
small positive scalar $t$ satisfies
$q_p(t^{-1}f)\leq a_n$; equivalently,
$f\in tU_n$.

Next, since $ |s+t|^p\leq |s|^p+|t|^p$ for $s,t\in\mathbb R$ and $0<p<1$,  we see that, if $f,g\in U_{n+1}$, then
$   q_p(f+g)
    \leq q_p(f)+q_p(g)
    \leq 2a_{n+1}
    \leq a_n$.Thus
$
    U_{n+1}+U_{n+1}\subseteq U_n
$.

We next prove that every $U_n$ is $\beta$-closed. If
$E\in\Sigma$ and $\mu(E)<\infty$, then
$\chi_E\in B_0(\Omega,\mu)$, so the map
\[
    f\longmapsto q_E(f)
       :=\int_E |f|^p\,d\mu
       =Q_{\chi_E}(f)
\]
is $\beta$-continuous. By semifiniteness of $\mu$,
\[
    q_p(f)
       =\sup\left\{
          q_E(f): E\in\Sigma,\ \mu(E)<\infty
        \right\}.
\]
Consequently, $q_p$ is lower semicontinuous with respect
to $\beta$. Hence each sublevel set
\[
    U_n=\{f\in L^p(\Omega,\Sigma,\mu):q_p(f)\leq a_n\}
\]
is $\beta$-closed. We have proved that $\mathcal U$ is
a closed string.

It remains to show that this string is not topological.
Suppose, to the contrary, that $U_1$ is a
$\beta$-neighbourhood of zero. Since
\[
    q_p(tf)=t^p q_p(f)\qquad(t>0),
\]
the set
\[
    tU_1=\{f\in L^p(\Omega,\Sigma,\mu):q_p(f)\leq t^p a_1\}
\]
is a $\beta$-neighbourhood of zero for every $t>0$.
It follows that every set of the form
\[
    \{f\in L^p(\Omega,\Sigma,\mu):q_p(f)<\varepsilon\},
    \qquad \varepsilon>0,
\]
contains a $\beta$-neighbourhood of zero. Thus $q_p$
is $\beta$-continuous at zero, and therefore
$
    \tau_p\subseteq\beta
$.
Since we already know that $\beta\subseteq\tau_p$, this
would imply $\beta=\tau_p$, contradicting
Proposition~\ref{boudtau} and
$\mu(\Omega)=\infty$.

Therefore $U_1$ is not a $\beta$-neighbourhood. In
particular, $\mathcal U$ is not topological, and
$(L^p(\Omega,\Sigma,\mu),\beta)$ is not barrelled in the AEK sense.
\end{proof}

\begin{theorem} 
\label{thm:bornological-strict}
Let $(\Omega,\Sigma,\mu)$ be a semifinite measure space and
let $0<p<1$. Then the strict-topology space $(L^p(\Omega,\Sigma,\mu),\beta)$ is
bornological in the sense of AEK if and
only if
$
    \mu(\Omega)<\infty
$.
\end{theorem}

\begin{proof}
Suppose first that $\mu(\Omega)<\infty$. By
Proposition~\ref{boudtau}, $\beta=\tau_p$.
Consider the set
\[
    K=\{f\in L^p(\Omega,\Sigma,\mu):q_p(f)\leq 1\}.
\]
This set is a bounded neighbourhood of zero in
$(L^p(\Omega,\Sigma,\mu),\beta)$. Indeed, it contains the open unit ball
$\{f:q_p(f)<1\}$, and it is bounded because
$
    \sup_{f\in K}q_p(f)\leq 1
$.

Let $\mathcal U=(U_n)$ be an arbitrary bornivorous string
in $(L^p(\Omega,\Sigma,\mu),\beta)$. Since $K$ is bounded and each $U_n$
absorbs every bounded subset of $L^p(\Omega,\Sigma,\mu)$, for every $n$ there
exists $r_n>0$ such that
$
    K\subseteq r_nU_n
$.
Equivalently,
$
    r_n^{-1}K\subseteq U_n
$.
Since $r_n^{-1}K$ is a neighbourhood of zero, $U_n$
is a neighbourhood of zero. This holds for every $n$,
so $\mathcal U$ is topological. Thus $(L^p(\Omega,\Sigma,\mu),\beta)$ is
bornological in the AEK sense.

Conversely, suppose that $\mu(\Omega)=\infty$. As in the
proof of Theorem~\ref{thm:barrelled-strict}, choose
$a_n=2^{-n}$ and put
\[
    U_n=\{f\in L^p(\Omega,\Sigma,\mu):q_p(f)\leq a_n\},
    \qquad n\in\mathbb N.
\]
The proof of Theorem~\ref{thm:barrelled-strict} shows
that $\mathcal U=(U_n)$ is a closed string and that
$U_1$ is not a $\beta$-neighbourhood.

We show that this string is bornivorous. Let
$M\subseteq L^p(\Omega,\Sigma,\mu)$ be an arbitrary $\beta$-bounded set.
By Proposition~\ref{boudtau}, $M$ is also
$\tau_p$-bounded. Hence
$
    C_M:=\sup_{f\in M}q_p(f)<\infty
$.
Fix $n\in\mathbb N$. Choose $r_n>0$ sufficiently large
$
    r_n^{-p}C_M\leq a_n
$.
Then, for every $f\in M$,
\[
    q_p(r_n^{-1}f)
       =r_n^{-p}q_p(f)
       \leq r_n^{-p}C_M
       \leq a_n.
\]
Thus $r_n^{-1}f\in U_n$, or equivalently
$f\in r_nU_n$. We have therefore shown that
$
    M\subseteq r_nU_n 
$.
Since $M$ was an arbitrary bounded subset of $X$,
each $U_n$ absorbs every bounded subset. Hence
$\mathcal U$ is a bornivorous string.

However, $\mathcal U$ is not topological, because
$U_1$ is not a $\beta$-neighbourhood. Consequently,
$(L^p(\Omega,\Sigma,\mu),\beta)$ is not bornological in the AEK sense.
\end{proof}

\begin{remark}
Some remarks on terminology are in order. Various definitions of barrelledness and bornologicality have been proposed in the non-locally convex setting, and some authors have used ultrabarrelledness and ultrabornologicality to distinguish between them. Here we adopt the approach of Adasch–Ernst–Keim \cite[Sections~6 and~11]{AdaschErnstKeim1978}. The notions of barrelledness and bornologicality used above are those of general topological vector spaces and do not require local convexity.
It is worth noting that in \cite[Chapter 1, p.~17]{Khan2013} these concepts are presented with a different definition. There a TVS is called ultrabornological if every bounded linear map from it into an arbitrary TVS is continuous. This is exactly the mapping property used in our definition of bornologicity. Thus, in the present setting, bornologicity in the sense of AEK agrees with ultrabornologicality in the sense of \cite{Khan2013}. However, ultrabarrelledness in \cite{Khan2013} is a different and stronger property.
\end{remark}

We conclude this section with a corollary of the previous results.

\begin{corollary}
\label{thm:metrizability-strict}
Let $0<p<1$, and let $(\Omega,\Sigma,\mu)$ be a
localizable measure space. Then the strict topology
$\beta$ on $L^p(\Omega,\Sigma,\mu)$ is metrizable
if and only if
$ \mu(\Omega)<\infty$.
\end{corollary}

\begin{proof}
Suppose that $(L^p(\Omega,\Sigma,\mu),\beta)$ is metrizable. By   Theorem \ref{thm:complete-localizable} $(L^p(\Omega,\Sigma,\mu),\beta)$
is complete. Since it is also Hausdorff, it is an
$F$-space and hence a Baire space. By the Baire-space theorem of Adasch--Ernst--Keim,
every Baire topological vector space is barrelled
in their  sense. Thus $(L^p(\Omega,\Sigma,\mu),\beta)$
is AEK-barrelled. Theorem~\ref{thm:barrelled-strict}
now yields
$
    \mu(\Omega)<\infty
$.

The converse is clear by Proposition \ref{boudtau}.  
\end{proof}

\section{Group algebra on discrete groups}

Throughout this section, $G$ is a discrete group and $0<p<1$. Haar measure is counting measure, and
\[
 \ell^p(G)=\left\{f:G\to\bb C:\sum_{x\in G}|f(x)|^p<\infty\right\}.
\]
For $f,g\in\ell^p(G)$, convolution is
\[
 (f*g)(x)=\sum_{y\in G}f(y)g(y^{-1}x).
\]
The series is absolutely convergent: since $0<p<1$, $\ell^p(G)\subseteq\ell^1(G)$, and every $\ell^1$ function is bounded. Moreover, it is easily seen that 
\[
q_p(f*g)\leq \sum_{x\in G}\sum_{y\in G}|f(y)|^p|g(y^{-1}x)|^p
=q_p(f)q_p(g),
\]
so $f*g\in\ell^p(G)$. Note that the converse is also hold; see \cite{zel} and for a generalization of it \cite{maghak}.

Now an elementary observation.  
\begin{lemma}\label{lem:conv-weight}
For each fixed $g\in\ell^p(G)$ and $\varphi\in c_0(G)$, the function
\[
 \psi(y)=\left(\sum_{z\in G}|g(z)|^p|\varphi(yz)|^p\right)^{1/p}
\]
belongs to $c_0(G)$.
\end{lemma}

\begin{proof}
The series is bounded uniformly in $y$ by
$\norm{\varphi}_\infty^p\sum_z|g(z)|^p$. Given $\varepsilon>0$, choose a finite set $F\subseteq G$ such that
$
 \sum_{z\notin F}|g(z)|^p<\varepsilon
$.
The contribution of $G\setminus F$ to $\psi(y)^p$ is at most
$\norm{\varphi}_\infty^p\varepsilon$, uniformly in $y$. For the finite sum over $F$, each function $y\mapsto\varphi(yz)$ belongs to $c_0(G)$, so the finite sum tends to zero at infinity. Letting $\varepsilon\to0$ gives   $\psi(y)\to0$ at infinity.
\end{proof}

Now we give the main result of this section.

\begin{theorem}\label{thm:separate}
For every discrete group $G$ and $0<p<1$, convolution is separately continuous on $(\ell^p(G),\beta)$. In particular,   $(\ell^p(G),\beta)$ is a complete semitopological algebra.
\end{theorem}

\begin{proof}
Fix $g\in\ell^p(G)$ and $\varphi\in c_0(G)$. By the inequality
$|\sum_j a_j|^p\leq\sum_j|a_j|^p$ for $0<p<1$,
\[
\begin{aligned}
 \sum_{x\in G}|\varphi(x)(f*g)(x)|^p
 &\leq\sum_{x\in G}\sum_{y\in G}
 |\varphi(x)|^p|f(y)|^p|g(y^{-1}x)|^p\\
 &=\sum_{y\in G}|f(y)|^p
   \sum_{z\in G}|g(z)|^p|\varphi(yz)|^p\\
 &=\sum_{y\in G}|f(y)|^p|\psi(y)|^p,
\end{aligned}
\]
where $\psi$ is as in Lemma~\ref{lem:conv-weight}. Since $\psi\in c_0(G)$, the right-hand side is one of the strict-topology defining quantities evaluated at $f$. Thus $f\mapsto f*g$ is $\beta$-continuous. For continuity in the second variable, fix $f$ and define
\[
\theta(z)=\left(\sum_{y\in G}|f(y)|^p|\varphi(yz)|^p\right)^{1/p}.
\]
The same finite-support approximation used in Lemma~\ref{lem:conv-weight}, now applied to $f$, shows that $\theta\in c_0(G)$. Reordering the nonnegative sum above gives
\[
\sum_{x\in G}|\varphi(x)(f*g)(x)|^p
\leq\sum_{z\in G}|g(z)|^p|\theta(z)|^p,
\]
which proves continuity in $g$. Completeness for arbitrary (not necessarily countable) discrete groups follows from Theorem~\ref{thm:complete-localizable}.
\end{proof}

We conclude the paper by the following result. Compare it with the its countrpart in locally convex setting \cite{maghakse,sam1,sam2}.

\begin{proposition}\label{prop:joint}
Convolution on $(\ell^p(G),\beta)$ is jointly continuous if and only if $G$ is finite.
\end{proposition}

\begin{proof}
If $G$ is finite, then $\ell^p(G)$ is finite-dimensional and $\beta=\tau_p$. Moreover,
$
 q_p(f*g)\leq q_p(f)q_p(g)
$,
so convolution is jointly continuous.

Suppose that $G$ is infinite. Direct the finite subsets $F\subseteq G$ by inclusion and choose $x_F\in G\setminus F$. Then $(x_F)$ eventually leaves every finite subset of $G$. Since $c_0(G)$ consists precisely of the functions vanishing at infinity,
\[
 \delta_{x_\alpha}\longrightarrow0
 \quad\text{and}\quad
 \delta_{x_\alpha^{-1}}\longrightarrow0
 \qquad\text{in }\beta.
\]
However,
$
 \delta_{x_\alpha}*\delta_{x_\alpha^{-1}}=\delta_e
$
for every $\alpha$, where $e$ is the identity of $G$. Since $\delta_e\ne0$, joint continuity at $(0,0)$ is impossible.
\end{proof}

\section*{Declarations} 
\noindent\textbf{Competing Interests:} No potential conflict of interest was reported by the author.\\
 \textbf{Funding Information:} This research did not receive any specific grant from funding agencies in the public, commercial, or not-for-profit sectors.\\
\textbf{Author contribution:} Saeid Maghsoudi is the sole author and contributed to all aspects of this work, including conceptualization, methodology, analysis, and preparation of the manuscript.\\
 \textbf{Data Availability Statement:} Not applicable.

\end{document}